\documentclass[11pt]{amsart}

\usepackage{lineno}
\usepackage{centernot}
\usepackage{graphicx}%
\usepackage{multirow}%
\usepackage{amsmath,amssymb,amsfonts}%
\usepackage{tikz-cd}
\usepackage{amsthm}%
\usepackage{mathrsfs}%
\usepackage[title]{appendix}%
\usepackage{xcolor}%
\usepackage{textcomp}%
\usepackage{manyfoot}%
\usepackage{booktabs}%
\usepackage{algorithm}%
\usepackage{algorithmicx}%
\usepackage{algpseudocode}%
\usepackage{listings}%
\usepackage{float}
\usepackage{hyperref}

\theoremstyle{plain}
\newtheorem{thm}{Theorem}[section]
\newtheorem{theorem}[thm]{Theorem}
\newtheorem{lemma}[thm]{Lemma}
\newtheorem{corollary}[thm]{Corollary}
\newtheorem{proposition}[thm]{Proposition}

\theoremstyle{definition}
\newtheorem{definition}[thm]{Definition}
\newtheorem{example}[thm]{Example}

\newtheorem{remark}[thm]{Remark}

\numberwithin{equation}{section}

\newcommand{\interior}[1]{{\kern0pt#1}^{\mathrm{o}}}

\newcommand{\emor}{\mathop{\rm End}\nolimits}

\begin{document}
	
	
	\title[$\sigma^{(m,n)}$-Semicommutative Rings]{$\sigma^{(m,n)}$-Semicommutative Rings}
	
	\author[Sanjiv Subba]{Sanjiv Subba $^\dagger$}
	
	\address{$^\dagger$Department of Mathematical and Computational Sciences\\ National Institute of Technology Karnataka, Surathkal\\  Mangaluru –575025\\ India}
	\email{sanjivsubba59@gmail.com}
	\author[Tikaram Subedi]{Tikaram Subedi  {$^{\dagger *}$}}
	\address{$^{\dagger * }$Department of Mathematics\\  National Institute Of Technology  Meghalaya\\ Sohra, Shillong-793108\\ India}
	\email{tikaram.subedi@nitm.ac.in}
	
	.
	
	
	\begin{abstract}
		The use of ring endomorphisms to study classical ring-theoretic properties has led to the development of several important insights and notions. In this paper, we introduce and investigate the class of $\sigma^{(m,n)}$-semicommutative rings, which extends the notion of semicommutative rings via a non-zero ring endomorphism $\sigma$ and fixed non-negative integers $m$ and $n$. We examine the fundamental structural properties of these rings, provide explicit examples illustrating the independence of the parameters $(m,n)$ and the asymmetry between $\sigma^{(m,n)}$- and $\sigma^{(n,m)}$-semicommutativity, and prove that every $\sigma$-rigid ring is $\sigma^{(m,n)}$-semicommutative for all $(m,n) \in \mathbb{Z}^+ \times \mathbb{Z}^+$ with $m < n$, establishing a partial converse under suitable conditions. Furthermore, we study the preservation of $\sigma^{(m,n)}$-semicommutativity across matrix subrings $R_n(S)$, skew power series rings, and polynomial extensions. In particular, we show that if the skew power series ring $R[[x;\sigma]]$ is semicommutative, then $R$ is $\sigma^{(0,n)}$-semicommutative for every non-negative integer $n$, with a converse holding within the class of $\sigma$-SPA rings. Finally, for Armendariz rings we establish necessary and sufficient conditions for $\sigma^{(m,n)}$-semicommutativity to transfer among polynomial rings and Laurent polynomial rings.
		
	\end{abstract}

	\maketitle
	\section{Introduction}
	\quad Semicommutativity is an important ring-theoretic property that captures a form of commutativity among zero products in non-commutative rings. A ring $R$ is called semicommutative (\cite{Mc}) if $ab=0$ implies $aRb=0$ for any $a,b\in R$. The notion of semicommutativity has been investigated substantially in connection with other ring-theoretic conditions and polynomial extensions. Anderson and Camillo (\cite{anderson}) studied zero-product conditions in rings, while subsequent works explored the relationships between semicommutativity, reversibility and related properties. Several generalizations and applications have also emerged (for more details see  \cite{osar}, \cite{rpr}, \cite{Mc} , \cite{pws}).
Semicommutativity is closely related to several other important classes of rings, including \textit{reduced}, \textit{reversible}, and \textit{Abelian} rings. Recall that a ring $R$ is called \emph{reduced} (\cite{s.red}) if it has no non-zero nilpotent elements, \emph{reversible} (\cite{sem}) if $ab=0$ implies $ba=0$ for any $a,b \in R$, and \emph{Abelian} (\cite{s.red}) if every idempotent element is central. The relationship among these rings is well established by the following unidirectional hierarchy:
$$
\text{Reduced} \implies \text{Reversible} \implies \text{Semicommutative} \implies \text{Abelian}.
$$

\quad The use of ring endomorphisms in extending classical ring-theoretic properties has led to several important notions, including \(\sigma\)-rigidity (\cite{osar}) and the \(\sigma\)-skew Armendariz property (\cite{spa}). These developments provide a natural motivation for investigating semicommutativity through ring endomorphisms. In this paper, we introduce the notion of \textit{\( \sigma^{(m,n)} \)-semicommutative} rings for fixed non-negative integers $m$ and $n$ and non-zero endomorphism $\sigma$, which reduce to ordinary semicommutative rings when $m = n = 0$.  

\quad Throughout this paper, all rings are assumed to be associative with unity unless otherwise stated. The identity endomorphism of a ring is denoted by $\iota$, while $\sigma$ represents a non-zero ring endomorphism. For a given ring $R$, we use the notations $\mathrm{End}(R)$ for the ring of endomorphisms of $R$, $R[x]$ for the polynomial ring over $R$, $R[x,x^{-1}]$ for the Laurent polynomial ring over $R$, and $R[[x]]$ for the power series ring over $R$. In addition, $E_{ij}$ denotes the $n \times n$ matrix with a $1$ in the $(i,j)^{th}$ position and zeros elsewhere, while $\mathbb{Z}^+$ represents the set of all positive integers. For any ring $S$, the ring $R_n(S)$ is defined as:
$$
R_n(S) = \left\{ \begin{pmatrix}
a & a_{12} & \dots & a_{1(n-1)} & a_{1n} \\
0 & a & \dots & a_{2(n-1)} & a_{2n} \\
\vdots & \vdots & \ddots & \vdots & \vdots \\
0 & 0 & \dots & a & a_{(n-1)n} \\
0 & 0 & \dots & 0 & a
\end{pmatrix} : a, a_{ij} \in S, \; i < j \right\}.
$$	
			
\section{$\mathbf{\sigma}^{\mathbf{(\textit{m},\textit{n})}}$-semicommutativity}

\begin{definition}\label{defsigmap}
Let  $m$ and $n$ be fixed non-negative integers and $\sigma (\neq 0)\in \emor(R)$. We call $R$  ``\textit{$\sigma^{(m,n)}$-semicommutative}" if for any $x,y\in R$, $xy=0$ implies $\sigma^{m}(x)R\sigma^{n}(y)=0$. 
\end{definition}

\begin{remark}\rm
	\begin{enumerate}
		\item The class of semicommutative rings coincides with the class of $\sigma^{(0,0)}$-semicommutative rings (or equivalently,  $\iota^{(m,n)}$-semicommutative rings for all non-negative integers $m$ and $n$, where $\iota$ denotes the identity endomorphism).
		
		\item If $R$ is a semicommutative ring, then for any $\sigma(\neq 0)\in \emor(R)$, $R$ is $\sigma^{(n,n)}$-semicommutative for all positive integers $n$. The converse holds if $\sigma$ is an monomorphism. 
		
		\item 	If $R$ is $\sigma^{(m,n)}$-semicommutative and $S$ a subring of $R$ with $\sigma(S)\subseteq S$, then $S$ is  $\sigma\mid_S^{(m,n)}$-semicommutative, where $\sigma\mid_S$ is the restriction  of $\sigma$ on $S$.
		
		\item If $\sigma (\neq 0)\in \emor(R)$ is nilpotent of index ${n}$, then $R$ is $\sigma^{(m,n)}$-semicommutative  (or $\sigma^{(n,m)}$-semicommutative) for any non-negative integer $m$.
		
	\end{enumerate}	
\end{remark} 
 There exist a semicommutative ring $R$ and $\sigma (\neq \iota)\in \emor(R)$ such that $R$ is  $\sigma^{(m,n)}$-semicommutative, but not $\sigma^{(k,l)}$-semicommutative for some   $(m,n),(k,l)\in \mathbb{Z}^+\times \mathbb{Z}^+$. In this regard, we have Example \ref{distinct power}.  On the other hand, in view of Example \ref{sigma p exm2}, there exists a ring $R$  with $\sigma\in \emor(R)$ such that $R$ is $\sigma^{(m,n)}$-semicommutative for all positive integers $m$ and $n$, but $R$ is not semicommutative.			
			
\begin{example}\label{distinct power}
	Let $t\geq 2$ be an integer and  $R=\prod_{i=1}^tS_i$, where each $S_i=S$, for some  semicommutative ring $S$. Then, $R$ is semicommutative. Define $\sigma\in \emor(R)$ via $\sigma((a_1,a_2,\dots, a_n))=(a_n,a_{n-1},\dots, a_1)$. Note that $\sigma^{2k}=\iota$ and $\sigma^{2k+1}=\sigma$, for any non-negative integer $k$. Let $A,B\in R$ be such that $AB=0$.
	Since $R$ is semicommutative, $ARB=0$. Suppose  $m$ and $n$ are non-negative integers of same parity. As $R$ is semicommutative, we get,
    
	\begin{equation*}
		\sigma^{m}(A)R\sigma^{n}(B)=\begin{cases}
			ARB=0,~\text{when~~$m$~and~$n$~are~ even}. \\
			\sigma(A)R\sigma(B)=0, ~\text{when~$m$~and~$n$~are~odd}. 
		\end{cases}
	\end{equation*}

	  Hence, $R$ is $\sigma^{(m,n)}$-semicommutative.
	
	Let  $k$ and  $l$ be non-negative integers of opposite parity. Take $X=(0,0, \dots, 0,1 ), Y=(1,0, 0,\dots, 0)$. So, $XY=0$. Note that
	\begin{equation*}
		\sigma^{k}(X)\sigma^{l}(Y)=\begin{cases}
			(0,0,\dots,0,1),~\text{when~~$k$~is~even~and~$l$~is~ odd}. \\
			(1,0,0\dots,0), ~~\text{when~~$k$~is~odd~and~$l$~is~ even}. 
		\end{cases}
	\end{equation*}
	So, $R$ is not $\sigma^{(k,l)}$-semicommutative. 
\end{example}

\begin{example}\label{sigma p exm2}
	Let	$S$ be a semicommutative ring and $R=\begin{pmatrix}
		S & 	S\\
		0 & 	S
	\end{pmatrix}$. Then, $R$ is not semicommutative, as $E_{11}E_{12}E_{22}=E_{12}\neq \textbf{0}$. Suppose $\sigma\in \emor(R)$, which is  defined via $\sigma\left(\begin{pmatrix}
		x & y\\
		0 &z
	\end{pmatrix} \right)=\begin{pmatrix}
		x & 0\\
		0 & 0
	\end{pmatrix}$.  Note that $\sigma^k\left(\begin{pmatrix}
		x & y\\
		0 &z
	\end{pmatrix} \right)=\begin{pmatrix}
		x & 0\\
		0 & 0
	\end{pmatrix}=\sigma\left(\begin{pmatrix}
		x & y\\
		0 & z
	\end{pmatrix} \right)$, for all positive integers $k$. Let $X=\begin{pmatrix}
		x & y\\
		0 & z
	\end{pmatrix}$,  $Y=\begin{pmatrix}
		x' & y'\\
		0 & z'
	\end{pmatrix}\in R$ be  such that $XY=\textbf{0}$. This implies that $xx'=0$. As $S$ is semicommutative, $xSx'=0$. Let $A=\begin{pmatrix}
		a & c\\
		0 & b
	\end{pmatrix}\in R$. Therefore, $\sigma^{m}(X)A\sigma^{n}(Y)=\begin{pmatrix}
		xax' & 0\\
		0 & 0
	\end{pmatrix}=\textbf{0}$ for any positive integers $m,n$. So, $R$ is $\sigma^{(m,n)}$-semicommutative. 
\end{example}

In the following example, we observe that,
$\sigma^{(m,n)}$-semicommutative need not be $\sigma^{(n,m)}$-semicommutative.

\begin{example}
Let $R=\begin{pmatrix}
	\mathbb{Z}_4 & \mathbb{Z}_4\\
	0 & \mathbb{Z}_4
\end{pmatrix}$ and $\sigma$ be defined as in Example \ref{sigma p exm2}. From Example \ref{sigma p exm2}, $R$ is $\sigma^{(0,n)}$-semicommutative for all positive integers $n$. Now, observe that $\begin{pmatrix}
2 & 1\\
0 & 0
\end{pmatrix}\begin{pmatrix}
2 & 1\\
0 & 2
\end{pmatrix}=0$. However, $\sigma^n\left(\begin{pmatrix}
2 & 1\\
0 & 0
\end{pmatrix}\right) \begin{pmatrix}
2 & 1\\
0 & 2
\end{pmatrix}=\begin{pmatrix}
0 & 2\\
0 & 0
\end{pmatrix}\neq 0$ for any $n\geq 1$. Therefore, $R$ is not $\sigma^{(n,0)}$-semicommutative.
\end{example}

It is easy to observe that for a reversible ring R;	$R$ is $\sigma^{(m,n)}$-semicommutative if and only if $R$ is $\sigma^{(n,m)}$-semicommutative.
 
\begin{proposition}\rm\label{sigma e=1}
	Let $R$ be a $\sigma^{(m,n)}$-semicommutative ring. Then, $\sigma^{n}(1)=\sigma^{m}(1)$ if and only if $\sigma^{n}(e)=\sigma^{m}(e)$ for all $e\in E(R)$.
\end{proposition}

\begin{proof}
	Suppose $\sigma^{n}(1)=\sigma^{m}(1)$ and $e\in E(R)$. Since $R$ is $\sigma^{(m,n)}$-semicommutative, $\sigma^{(m)}(e)R\sigma^{n}(1-e)=0=\sigma^{m}(1-e)R\sigma^{n}(e)$. So, $\sigma^{m}(e)\sigma^{n}(1-e)=0=\sigma^{m}(1-e)\sigma^{n}(e)$. This implies that  $\sigma^{m}(e)=\sigma^{n}(e)$. Whereas the converse is obvious.
\end{proof}
			
\begin{corollary} \label{cor sg}
	Suppose $R$ is $\sigma^{(0,n)}$-semicommutative ring. Then:
	\begin{enumerate}
		\item \label{cor sg1} $\sigma^{n}(1)=1$ if and only if $\sigma^{n} (e)=e$ for all $e\in E(R)$.
		\item  \label{cor sg1} If $\sigma^{n}(1)=1$, then $R$ is Abelian.
	\end{enumerate}
	
\end{corollary}

\begin{proof}
	\begin{enumerate}
		\item Follows from Proposition \ref{sigma e=1}.
		\item 	Let $e\in E(R)$. As $R$ is $\sigma^{(0,n)}$-semicommutative, $eR\sigma^{n}(1-e)=0=(1-e)R\sigma^{n}(e)$. By Proposition \ref{sigma e=1},  $\sigma^{n}(e)=e$, and so, $er(1-e)=(1-e)re$  for all $r\in R$. Therefore, $er=re$. Hence, $R$ is Abelian.
\end{enumerate}\end{proof}

\begin{definition}\cite{osar}
	Let  $\sigma\in \emor(R)$. Then, $\sigma$ is said to be \textit{rigid} if for any $x\in R$, $x\sigma(x)=0$ implies $x=0$. If there exists $\sigma\in \emor(R)$ which is rigid, then $R$ is said to be \textit{$\sigma$-rigid}\index{$\sigma$-rigid}.
\end{definition}
\begin{lemma}\cite{osar}\label{sgrigid1}
	If $\sigma\in \emor(R)$ is rigid, then $R$ is reduced and $\sigma$ is monomorphism.
\end{lemma}
\begin{lemma}\label{sgrigid}
	A ring $R$ is $\sigma$-rigid if and only if $R$ is $\sigma^n$-rigid for all positive integers $n$.
\end{lemma}

\begin{proof}
	$(\Rightarrow)$. For $n=1$, the result is trivially true. Now, we use induction  on $n$.	Suppose $\sigma^n(a)a=0$. Now, we have $\sigma^{n-1}(a)a\sigma(\sigma^{n-1}(a)a)=\sigma^{n-1}(a)a\sigma^n(a)\sigma(a)=0$.
	Since $\sigma$ is rigid, $\sigma^{n-1}(a)a=0$. As $R$ is reduced (by Lemma \ref{sgrigid1}), $a\sigma^{n-1}(a)=0$. Hence, by induction, $a=0$.\\
	$(\Leftarrow)$. The converse part is obvious.
\end{proof}

\begin{theorem}\label{rigid n sigma}
	If $R$ is $\sigma$-rigid, then $R$ is $\sigma^{(m,n)}$-semicommutative for all $(m,n)\in \mathbb{Z}^+\times \mathbb{Z}^+$ with $m<n$. The converse holds if $R$ is reduced and $\sigma$ is monomorphism.

\end{theorem}
\begin{proof}
	Let $R$ be  $\sigma$-rigid and $(m,n)\in \mathbb{Z}^+\times \mathbb{Z}^+ $ such that $m<n$. So, $n=m+l_0$ for some positive integer $l_0$. Now, suppose $a,b\in R$ and  $ab=0$. As $R$ is reduced (Lemma \ref{sgrigid1}), $ba=0$.  Now, $\sigma^{m}(a)r\sigma^{n}(b)\sigma^{l_0}(\sigma^{m}(a)r\sigma^{n}(b))=\sigma^{m}(a)r\sigma^{n}(ba)\sigma^{l_0}(r\sigma^{n}(b))=0$ for any $r\in R$. By Lemma \ref{sgrigid}, $R$ is $\sigma^{n}$-rigid. So, $\sigma^{m}(a)r\sigma^{n}(b)=0$. Therefore, $R$ is $\sigma^{(m,n)}$-semicommutative.
	
	For the converse part, assume that $a\sigma(a)=0$ for $a\in R$. Since $R$ is reduced, $\sigma(a)a=0$. As $R$ is $\sigma^{(0,1)}$-semicommutative, $\sigma(a)R\sigma(a)=0$. By reducedness of $R$, $\sigma(a)=0$. Since $\sigma$ is monomorphism, $a=0$.
\end{proof}

There exists a monomorphism $\sigma (\neq \iota)\in \emor(R)$ such that $R$ is $\sigma^{(m,n)}$-semicommutative for all $(m,n)\in \mathbb{Z}^+\times \mathbb{Z}^+$ but $R$ is not reduced (hence $R$ is not $\sigma$-rigid).
\begin{example}\label{sigma exm domain}
	Let  $R=R_2(D)$ and $\sigma\in \emor(R)$ be defined via $\sigma\left( \begin{pmatrix}
		x & y \\
		0 & x
	\end{pmatrix} \right)=\begin{pmatrix}
		x & -y \\
		0 & x
	\end{pmatrix}\vspace{0.2cm}$, where $D$ is a domain. Then, $\sigma$ is a monomorphism. Observe that $\sigma^{k}=\begin{pmatrix}
		x & (-1)^{k}y \\
		0 & x
	\end{pmatrix}$ for any  non-negative integer $k$. Clearly, $R$ is not reduced and hence  $\sigma$ is not rigid (by Lemma \ref{sgrigid1}). Let $m$ and $n$ be any non-negative integers. We show that $R$ is $\sigma^{(m,n)}$-semicommutative. Let $X=\begin{pmatrix}
		x & w \\
		0 & x
	\end{pmatrix}, Y=\begin{pmatrix}
		y & z \\
		0 & y
	\end{pmatrix}\in R$ be such that $XY=0$. Let $H=\begin{pmatrix}
		h & g \\
		0 & h
	\end{pmatrix}\in R$. So,
	
	\begin{equation}
		\begin{aligned}
			\sigma^{m}(X)H\sigma^{n}(Y)&=\begin{pmatrix}
				xhy & \hspace{0.5cm} (-1)^{n}xhz+xgy+(-1)^{m}why \vspace{0.2 cm} \\
				0 & xhy
			\end{pmatrix}		
		\end{aligned}
	\end{equation}
	Since $XY=0$, $xy=0$ and $xz+wy=0$. So, $x=0$ or $y=0$ . If $x=0$, then $wy=0$. So, $(-1)^{n}xhz+xgy+(-1)^{m}why=0$.  If $y=0$, then $xz=0$. So, $(-1)^{n}xhz+xgy+(-1)^{m}why=0$. Hence, $\sigma^{m}(X)H\sigma^{n}(Y)=0$. Therefore, $R$ is $\sigma^{(m,n)}$-semicommutative.
\end{example}
There exists a reduced ring $R$ with $\sigma\in \emor(R)$ such that $R$ is $\sigma^{(m,n)}$-semicommutative for all $(m,n)\in \mathbb{Z}^+\times \mathbb{Z}^+$, where $\sigma$ is not monomorphism and $R$ is not $\sigma$-rigid.

\begin{example}
	Let $K$ be a field and $\sigma\in \emor(K[x])$ be defined by $\sigma(p(x))=p(0)$, $p(x)\in K[x]$. $R$ is not $\sigma$-rigid as $x\sigma(x)=0$ but $x\neq 0$. Additionally, it is easy to observe that $\sigma$ is not monomorphism. Since $K[x]$ is a domain, $R$ is $\sigma^{(m,n)}$-semicommutative for all $(m,n)\in \mathbb{Z}^+\times \mathbb{Z}^+$.
	
\end{example}

The proof of the following lemma is self-evident.
\begin{lemma}\label{sg reduced}
	A ring $R$ is reduced if and only if $ab^2=0$ implies $ab=0$ for any $a,b\in R$. 
\end{lemma}
\begin{remark}
\begin{enumerate}
    \item There exists a reduced ring $R$, positive integers $m,n$ and $\sigma\in \emor(R)$ such that $R$ is not $\sigma^{(m,n)}$-semicommutative (see Example \ref{distinct power}).
    \item \label{sgprop sub1}	If $\sigma\in \emor(R)$, then $\bar{\sigma}_n: R_n(R)\rightarrow R_n(R)$ defined via $\bar{\sigma}_n((a_{ij}))=(\sigma(a_{ij}))$ is an endomorphism of $R_n(R)$, where $n$ is a positive integer.
\end{enumerate}
	
\end{remark}
\begin{proposition}\rm\label{sgprop1}
 Let $R$ be a reduced ring. If $R$ is $\sigma^{(m, n)}$-semicommutative, then  $R_l(R)$ is $\bar{\sigma}_l^{(m, n)}$-semicommutative, for $l=2, 3$.
\end{proposition}
\begin{proof}
 \textbf{Case 1}, $l=2$:
		Let $X=\begin{pmatrix}
			x & w\\
			0 & x
		\end{pmatrix},  Y=\begin{pmatrix}
			y & z\\
			0 & y
		\end{pmatrix}\in R_2(R)$ be such that $XY=0$.  Let $S=\begin{pmatrix}
			s & t\\
			0 & s
		\end{pmatrix}$ be an arbitrary element of $R_2(R)$. Then, 
		\begin{equation}\label{sgprop1 eq 1}
			\begin{aligned} \bar{\sigma}_2^{m}(X)S\bar{\sigma}_2^{n}(Y) &=\begin{pmatrix}
					\sigma^{m}(x) & \sigma^{m}(w)\\
					0 & \sigma^{m}(x)
				\end{pmatrix}\begin{pmatrix}
					s & t\\
					0 & s
				\end{pmatrix}\begin{pmatrix}
					\sigma^{n}(y) & \sigma^{n}(z)\\
					0 & \sigma^{n}(y)
				\end{pmatrix}\\
				&=\begin{pmatrix}
					\sigma^{m}(x)s\sigma^{n}(y) & \hspace{0.3cm} \sigma^{m}(x)s\sigma^{n}(z)+\sigma^{m}(x)t\sigma^{n}(y)+\sigma^{m}(w)s\sigma^{n}(y)\\
					0 & \sigma^{m}(x)s\sigma^{n}(y)
				\end{pmatrix}
			\end{aligned}
		\end{equation}
		Since $XY=0$, $xy=0$, $xz+wy=0$. This yields that $0=(xz+wy)y=xzy+wy^2$. Since $R$ is reduced, $xy=0$ implies $xzy=0$. So, $wy^2=0$. By Lemma \ref{sg reduced}, $wy=0$. So, $xz=0$.	Since $R$ is $\sigma^{(m,n)}$-semicommutative, $\sigma^{m}(x)R\sigma^{n}(y)=\sigma^{m}(w)R\sigma^{n}(y)=\sigma^{m}(x)R\sigma^{n}(z)=0$. So, from equation \eqref{sgprop1 eq 1}, we get  $\bar{\sigma}_2^{m}(X)S\bar{\sigma}_2^{n}(Y)=0.$
		Therefore, $R_2(R)$ is $\bar{\sigma}_2^{(m,n)}$-semicommutative.\\
		\textbf{Case 2}, $l=3$: Let $X=\begin{pmatrix}
			x & x_{12} & x_{13}\\
			0 & x & x_{23}\\
			0 & 0 & x
		\end{pmatrix}, Y=\begin{pmatrix}
			y & y_{12} & y_{13}\\
			0 & y & y_{23}\\
			0 & 0 & y
		\end{pmatrix}\in R_3(
		R)$ be such that $XY=0$. Then, we obtain,
		\begin{equation}\label{sigmasr1}
			xy=0
		\end{equation}	
		\begin{equation}\label{sigmasr2}
			xy_{12}+x_{12}y=0	
		\end{equation}
		\begin{equation}\label{sigmasr3}
			xy_{13}+x_{12}y_{23}+x_{13}y=0	
		\end{equation}
		\begin{equation}\label{sigmasr4}
			xy_{23}+x_{23}y=0	
		\end{equation}
		From equation \eqref{sigmasr1} and $R$ being $\sigma^{(m,n)}$-semicommutative, we get 
		\begin{equation}\label{sigmasr5}
			\sigma^{m}(x)R\sigma^{n}(y)=0	
		\end{equation}
		From equation \eqref{sigmasr2}, we get $0=(xy_{12}+x_{12}y)y=xy_{12}y+x_{12}y^2$. Since $R$ is reduced, $x_{12}y^2=0$. By Lemma \ref{sg reduced}, $x_{12}y=0$. So, from equation \eqref{sigmasr2}, we get $xy_{12}=0$. Hence,
		
		\begin{equation}\label{sigmasr6}
			\sigma^{m}(x)R\sigma^{n}(y_{12})=0=\sigma^{m}(x_{12})R\sigma^{n}(y)
		\end{equation}
		
		Similarly, from equation \eqref{sigmasr4}, we get, 
		$x_{23}y=0=xy_{23}$. Hence, 
		\begin{equation}\label{sigmasr8}
			\sigma^{m}(x_{23})R\sigma^{n}(y)=0=\sigma^{m}(x)R\sigma^{n}(y_{23})	
		\end{equation}
		
		From equation \eqref{sigmasr3}, $	0=(xy_{13}+x_{12}y_{23}+x_{13}y)y=	xy_{13}y+x_{12}y_{23}y+x_{13}y^2=x_{13}y^2$. So, $x_{13}y=0$. Again from equation \eqref{sigmasr3}, $0=x(xy_{13}+x_{12}y_{23})=x^2y_{13}+xx_{12}y_{23}=x^2y_{13}$, that is, $xy_{13}=0$. From equation \eqref{sigmasr3}, $x_{12}y_{23}=0$. Hence, 
		\begin{equation}\label{sigmasr7}
			\sigma^{m}(x)R\sigma^{n}(y_{13})=\sigma^{m}(x_{12})R\sigma^{n}(y_{23})=\sigma^{m}(x_{13})R\sigma^{n}(y)=0
		\end{equation}

		Let $A=\begin{pmatrix}
			a & a_{12} & a_{13}\\
			0 & a & a_{23}\\
			
			0 & 0 & a
		\end{pmatrix}\in R_3(R)$. Then, 
		\begin{equation}\label{sigmasr9}
			\begin{aligned}
				\bar{\sigma}_3^{m}(X)A\bar{\sigma}_3^{n}(Y)&=\begin{pmatrix}
					\sigma^{m}(x) & \sigma^{m}(x_{12}) & \sigma^{m}(x_{13})\\
					0 & \sigma^{m}(x) & \sigma^{m}(x_{23})\\
					0 & 0 & \sigma^{m}(x)
				\end{pmatrix}\begin{pmatrix}
					a & a_{12} & a_{13}\\
					0 & a & a_{23}\\
					
					0 & 0 & a
				\end{pmatrix}\begin{pmatrix}
					\sigma^{n}(y) & \sigma^{n}(y_{12}) & \sigma^{n}(y_{13})\\
					0 & \sigma^{n}(y) & \sigma^{n}(y_{23})\\
					
					0 & 0 & \sigma^{n}(y)
				\end{pmatrix}\\
				&=\begin{pmatrix}
					p & p_{12} & p_{13}\\
					0 & p & p_{23}\\
					0 & 0 & p
				\end{pmatrix}
			\end{aligned}
		\end{equation}
		
		where, \\ $\begin{aligned}
			p=&	\sigma^{m}(x)a\sigma^{n}(y),\\
			p_{12}=&\sigma^{m}(x)a\sigma^{n}(y_{12})+\sigma^{m}(x)a_{12}\sigma^{n}(y)+\sigma^{m}(x_{12})a\sigma^{n}(y),\\
			p_{13}=&	\sigma^{m}(x)a\sigma^{n}(y_{13})+	\sigma^{m}(x)a_{12}\sigma^{n}(y_{23})+	\sigma^{m}(x_{12})a\sigma^{n}(y_{23})+\sigma^{m}(x)a_{13}\sigma^{n}(y)+\\
            &\sigma^{m}(x_{12})a_{23}\sigma^{n}(y)+\sigma^{m}(x_{13})a\sigma^{n}(y),\\ p_{23}=&\sigma^{m}(x)a\sigma^{n}(y_{23})+\sigma^{m}(x)a_{23}\sigma^{n}(y)+\sigma^{m}(x_{23})a\sigma^{n}(y).
		\end{aligned}$\\ Using equations \eqref{sigmasr5}, \eqref{sigmasr6}, \eqref{sigmasr8}, \eqref{sigmasr7}, and \eqref{sigmasr9}, we get $p=p_{ij}=0$ for $i=1,2$ and $j=2,3.$ Hence, $	\bar{\sigma}_3^{m}(X)A\bar{\sigma}_3^{n}(Y)=0.$\end{proof}

As a result of Proposition \ref{sgprop1}, we obtain \cite[Corollary 2.3]{s.red} and \cite[Corollary 2.4]{s.red}, which is provided below: 

\begin{corollary}
	Let $R$ be a reduced ring. Then, $R_l(R)$ is semicommutative for $l=2, 3$.
\end{corollary}

Now, we observe that Proposition \ref{sgprop1}   cannot be extended to any integer $l\geq 4$, as illustrated in the following example.
\begin{example}
	Let $R$ be a $\sigma$-rigid ring and $l\geq 4$ be an integer. Then, by Theorem \ref{rigid n sigma}, $R$ is $\sigma^{(m,n)}$-semicommutative for any pair of non-negative integers $(m,n)$ such that $m<n$.  Observe that 
	$E_{12}E_{n-1,n}=\textbf{0}$ in $R_l(R)$. By \cite[Proposition 5]{ore ext}, $\sigma(e)=e$ for all $e\in E(R)$. So, $\bar{\sigma}_l^{m}(E_{12})E_{2,n-1}\bar{\sigma}_l^{n}(E_{n-1,n})=E_{1n}\neq \textbf{0}$. Hence, $R_l(R)$ is not $\bar{\sigma}^{(m,n)}_l$-semicommutative.	
\end{example}

\begin{corollary}
	Let $R$ be a $\sigma$-rigid which is $\sigma^{(m,n)}$-semicommutative ring. Then, $R_l(R)$ is $\bar{\sigma}_l^{(m,n)}$ semicommutative if and only if $l\leq 3$.
\end{corollary}

In Proposition \ref{sgprop1}, if we use a slightly weaker condition ``semicommutativity" in place of ``reducedness", then the proposition does not hold, as illustrated in the following example.

\begin{example}\label{R2sigmamnex}
	$R=R_2(\mathbb{H})$ and  $\sigma\in \emor(R)$ be defined via $\sigma\left(\begin{pmatrix}
		x & y\\
		0 & x
	\end{pmatrix} \right)=\begin{pmatrix}
		x & -y\\
		0 & x
	\end{pmatrix}$. Moreover, observe that $R$ is semicommutative. 
	Then,\\
	$\bar{\sigma}_2^n\left(\begin{pmatrix}
		\begin{pmatrix}
			x & y\\
			0 & x
		\end{pmatrix} &	\begin{pmatrix}
			z & w\\
			0 & z
		\end{pmatrix} \vspace{0.2 cm}\\
		\begin{pmatrix}
			0 & 0\\
			0 & 0
		\end{pmatrix} & 	\begin{pmatrix}
			x & y\\
			0 & x
		\end{pmatrix}
	\end{pmatrix} \right)=\begin{pmatrix}
		\begin{pmatrix}
			x & (-1)^ny\\
			0 & x
		\end{pmatrix} &	\begin{pmatrix}
			z & (-1)^nw\\
			0 & z
		\end{pmatrix} \vspace{0.2 cm}\\
		\begin{pmatrix}
			0 & 0\\
			0 & 0
		\end{pmatrix} & 	\begin{pmatrix}
			x & (-1)^ny\\
			0 & x
		\end{pmatrix}
	\end{pmatrix}$ for any $\begin{pmatrix}
		\begin{pmatrix}
			x & y\\
			0 & x
		\end{pmatrix} &	\begin{pmatrix}
			z & w\\
			0 & z
		\end{pmatrix} \vspace{0.2 cm}\\
		\begin{pmatrix}
			0 & 0\\
			0 & 0
		\end{pmatrix} & 	\begin{pmatrix}
			x & y\\
			0 & x
		\end{pmatrix}
	\end{pmatrix} \vspace{0.3cm}\in R_2(R)$ and for any non-negative integer $n$. Let 
	$X=\begin{pmatrix}
		\begin{pmatrix}
			0 & i\\
			0 & 0
		\end{pmatrix} &	\begin{pmatrix}
			j & 0\\
			0 & j
		\end{pmatrix} \vspace{0.2 cm}\\
		\begin{pmatrix}
			0 & 0\\
			0 & 0
		\end{pmatrix} & 	\begin{pmatrix}
			0 & i\\
			0 & 0
		\end{pmatrix}
	\end{pmatrix}, Y=\begin{pmatrix}
		\begin{pmatrix}
			j & 1\\
			0 & j
		\end{pmatrix} &	\begin{pmatrix}
			j & 0\\
			0 & j
		\end{pmatrix} \vspace{0.2 cm}\\
		\begin{pmatrix}
			0 & 0\\
			0 & 0
		\end{pmatrix} & 	\begin{pmatrix}
			j & 1\\
			0 & j
		\end{pmatrix}
	\end{pmatrix}\in R_2(R)$. Clearly, $X^2=0$.  If $m$ and $n$ are non-negative even integers,  then \\
	
	$\begin{aligned}
		\bar{\sigma}_2^{m}(X)Y\bar{\sigma}_2^{n}(X)=& \begin{pmatrix}
			\begin{pmatrix}
				0 & i\\
				0 & 0
			\end{pmatrix} &	\begin{pmatrix}
				j & 0\\
				0 & j
			\end{pmatrix}  \vspace{0.2 cm}\\
			\begin{pmatrix}
				0 & 0\\
				0 & 0
			\end{pmatrix} & 	\begin{pmatrix}
				0 & i\\
				0 & 0
			\end{pmatrix}
		\end{pmatrix}\begin{pmatrix}
			\begin{pmatrix}
				j & 1\\
				0 & j
			\end{pmatrix} &	\begin{pmatrix}
				j & 0\\
				0 & j
			\end{pmatrix}  \vspace{0.2 cm}\\
			\begin{pmatrix}
				0 & 0\\
				0 & 0
			\end{pmatrix} & 	\begin{pmatrix}
				j & 1\\
				0 & j
			\end{pmatrix}
		\end{pmatrix}\begin{pmatrix}
			\begin{pmatrix}
				0 & i\\
				0 & 0
			\end{pmatrix} &	\begin{pmatrix}
				j & 0\\
				0 & j
			\end{pmatrix} \vspace{0.2 cm}\\
			\begin{pmatrix}
				0 & 0\\
				0 & 0
			\end{pmatrix} & 	\begin{pmatrix}
				0 & i\\
				0 & 0
			\end{pmatrix}\vspace{0.3 cm}
		\end{pmatrix}  \\  
		=&\begin{pmatrix}
			\begin{pmatrix}
				0 & 0\\
				0 & 0
			\end{pmatrix} &	\begin{pmatrix}
				0 & -2i\\
				0 & 0
			\end{pmatrix} \vspace{0.2 cm}\\
			\begin{pmatrix}
				0 & 0\\
				0 & 0
			\end{pmatrix} & 	\begin{pmatrix}
				0 & 0\\
				0 & 0
			\end{pmatrix}
		\end{pmatrix}\neq \textbf{0}
	\end{aligned}$\\
	
	Hence, $R_2(R)$ is not $\bar{\sigma}_2^{(m,n)}$-semicommutative.
\end{example} 

Recall that for a ring $R$ with $\sigma\in \emor(R)$,  the skew power series ring
$R[[x; \sigma]]$ (\cite{osar}) of $R$ consists of the power series in $x$ with coefficients in $R$ written on the left, subject to the rule $xa=\sigma(a)x$.
A ring $R$ is said to be Armendariz if for any $f(x)=\sum\limits_{i=0}^na_ix^i, g(x)=\sum\limits_{j=0}^mb_jx^j\in R[x]$, $f(x)g(x)=0$ implies $a_ib_j=0$ for all $i,j$. 
A ring $R$ with $\sigma\in \emor(R)$ is said to be \textit{skew power serieswise Armendariz (or $\sigma$-SPA)} (\cite{spa}) if for any $f(x)=\sum\limits_{i=0}^\infty a_ix^i, g(x)=\sum\limits_{j=0}^\infty b_jx^j \in R[[x;\sigma]]$, $f(x)g(x)=0$ implies $a_ib_j=0$ for all $i,j$.

\begin{theorem}
	If $R[[x;\sigma]]$ is a semicommutative ring, then $R$ is $\sigma^{(0,n)}$-semicommutative for any non-negative integer $n$. The converse holds if $R$ is a $\sigma$-SPA ring. 
\end{theorem}
\begin{proof}
	Suppose that $R[[x;\sigma]]$ is semicommutative. Let $a,b\in R$ be such that $ab=0$. Then, $aR[[x;\sigma]]b=0$.  Then, $arx^{n}b=0$ for any  $r\in R$ and non-negative integer $n$. This implies that $ar\sigma^{n}(b)x^{n}=0$. Thus, $aR\sigma^{n}(b)=0$. Hence $R$ is $\sigma^{(0,n)}$-semicommutative.
	
	Converse part: Let $R$ be a $\sigma$-SPA ring.   Firstly, we show that $R$ is semicommutative. Let $a,b,r\in R$ and $ab=0$. As $R$ is $\sigma^{(0,n)}$-semicommutative, $aR\sigma^{n}(b)=0$. Take $f(x)=arx^{n}, g(x)=b\in R[[x;\sigma]]$. Now, $f(x)g(x)=arx^{n}b=ar\sigma^{n}(b)x^{n}=0$. Since $R$ is $\sigma$-SPA, $arb=0$.
	Hence, $R$ is semicommutative. Let $p(x)=\sum\limits_{i=0}^\infty a_ix^i, q(x)=\sum\limits_{j=0}^\infty b_jx^j\in R[[x;\sigma]]$ be such that $p(x)q(x)=0$. Since $R$ is $\sigma$-SPA, $a_ib_j=0$. So,
	\begin{equation}\label{spower1}
		a_iR\sigma^{n}(b_j)=0	
	\end{equation}
	
	Then, we show that $p(x)R[[x;\sigma]]q(x)=0$.
	Suppose $l$ is any positive integer and $r\in R$. If $0<l\leq {n}$, then ${n}=l+l_1$ for some non-negative integer $l_1$.  Let $f(x)=a_irx^{l_1}, g(x)=\sigma^l(b_j)$. Then, $f(x)g(x)=a_ir\sigma^{n}(b_j)x^{l_1}$. By equation \eqref{spower1},  $f(x)g(x)=0$. As $R$ is $\sigma$-SPA, $a_ir\sigma^l(b_j)=0$. As $R$ is semicommutative and $r$ is arbitrary,  
	\begin{equation}\label{spower2}
		a_iR\sigma^l(b_j)=0,~~for~~all~~ 0\leq l\leq {n}	
	\end{equation}  If ${n}<l$, then there exist integers $q,p$ such that $l={n}q+p$, $0\leq p<{n}$. From equation \eqref{spower2}, $a_i\sigma^p(b_j)=0$. Since $R$ is $\sigma^{(0,n)}$-semicommutative, $a_iR\sigma^{n}(\sigma^p(b_j))=0=a_iR\sigma^{{n}+p}(b_j)$. So, $a_i\sigma^{{n}+p}(b_j)=0$. This implies that $a_iR\sigma^{n}(\sigma^{{n}+p}(b_j))=0=a_iR\sigma^{2{n}+p}$. Proceeding similarly, we obtain
	\begin{equation}\label{spower3}
		a_iR\sigma^{{n}q+p}(b_j)=0=a_iR\sigma^{l}(b_j)~~for~~l>{n}
	\end{equation}
	Let $s(x)=s_0+s_1x+s_2x^2+\cdots$ be any element of  $R[[x;\sigma]]$. Then, for any $k\geq 0$, $p(x)s_kx^kq(x)=a_0s_k\sigma^k(b_0)x^k+(a_0s_k\sigma^k(b_1)+a_1\sigma(s_k)\sigma^{k+1}(b_0))x^{k+1}+\cdots $. By equations  \eqref{spower2}, and \eqref{spower3},  we obtain $p(x)s_kx^kq(x)=0$. This implies that $p(x)s(x)q(x)=0$. Therefore, $R[[x;\sigma]]$ is semicommutative.
\end{proof}

If $\sigma\in \emor(R)$, then the map $\bar{\sigma}:R[x]\rightarrow R[x]$ defined via $\bar{\sigma}(\sum\limits_{i=0}^k a_ix^i)=\sum\limits_{i=0}^k \sigma(a_i)x^i$ is an endomorphism of $R[x]$. Furthermore, $\ddot{\bar{\sigma}}:R[[x,x^{-1}]]\rightarrow R[[x,x^{-1}]]$ defined via $\ddot{\bar{\sigma}}(\sum\limits_{i=l}^k a_ix^i)=\sum\limits_{i=l}^k \sigma(a_i)x^i$ is and endomorphism of $R[[x,x^{-1}]]$. Observe that $\bar{\sigma}$ extends $\sigma$ and $\ddot{\bar{\sigma}}$ extends $\bar{\sigma}$.

\begin{proposition}
Let $R$ be a ring and $\sigma\in \emor(R)$. Then, the following are equivalent:
\begin{enumerate}
	\item $R[x]$ is a $\bar{\sigma}^{(m,n)}$-semicommutative ring.
	\item $R[x,x^{-1}]$ is a $\ddot{\bar{\sigma}}$-semicommutative ring.
\end{enumerate}
\end{proposition}
\begin{proof}
   Clearly, it is sufficient to show $(1)\Rightarrow (2)$. Let $p(x), q(x)\in R[x,x^{-1}]$ be such that $p(x)q(x)=0$. For each $r(x)\in  R[x,x^{-1}]$, there exists a positive integer $l$ such  $r_1(x)=r(x)x^l,~ p_1(x)=p(x)x^l,~ q_1(x)=q(x)x^l\in R[x]$. Clearly, $p_1(x)q_1(x)=0$. So, $\bar{\sigma}^m(p_1(x))r_1(x)\bar{\sigma}^{n}(q_1(x))=0$. Therefore,  $\ddot{\bar{\sigma}}^m(p(x))r(x)\ddot{\bar{\sigma}}^{n}(q(x))=x^{-3l}\bar{\sigma}^m(p_1(x))r_1(x)\bar{\sigma}^{n}(q_1(x))=0$.   
\end{proof}

\begin{corollary}
Let $R$ be an Armendariz ring and $\sigma\in \emor(R)$. Then, the following are equivalent:
\begin{enumerate}
	\item $R$ is $\sigma^{(m,n)}$-semicommutative.
	\item $R[x]$ is $\bar{\sigma}^{(m,n)}$-semicommutative.
	\item $R[x,x^{-1}]$ is $\ddot{\bar{\sigma}}^{(m,n)}$-semicommutative.
\end{enumerate}
\end{corollary}

\begin{proposition}
Let $\sigma\in \emor(R)$ and $\phi:R\rightarrow S$ is an isomorphism. Then, $R$ is $\sigma^{(1,1)}$-semicommutative if and only if $S$ is ${(\phi\sigma\phi^{-1})}^{(1,1)}$-semicommutative.
\end{proposition}
\begin{proof}
$(\Rightarrow)$ Suppose $R$ is $\sigma^{(1,1)}$-semicommutative. Let $s_1s_2=0$ for some $s_1,s_2\in S$. Then, $s_i=\phi(r_i)$, $i=1,2$ and $r_i\in R$. So, $\phi(r_1r_2)=0$. Hence, $r_1r_2=0$. Since $R$ is $\sigma^{(1,1)}$-semicommutative, $\sigma(r_1)R\sigma(r_2)=0$. Let $s\in S$ be any arbitrary element $\sigma(r_1)\phi^{-1}(s)\sigma(r_2)=0$. So, $\sigma\phi^{-1}(\phi(r_1))\phi^{-1}(s)\sigma(\phi^{-1}\phi(r_2))=0$. This implies that $\phi\sigma\phi^{-1}(s_1)s\phi\sigma\phi^{-1}(s_2)=0$.\\
$(\Leftarrow).$ Suppose $S$ is $(\phi\sigma\phi^{-1})^{(1,1)}$-semicommutative. Let $r_1r_2=0$, $r_1,r_2\in R$. Then, $r_i=\phi^{-1}(s_i)$, for some $s_i\in S$. This implies that $\phi^{-1}(s_1s_2)=0$. So, $s_1s_2=0$. By hypothesis, $\phi\sigma\phi^{-1}(s_1)\phi(r)\phi\sigma\phi^{-1}(s_2)=0$ for any $r\in R$. So, $\sigma(r_1)r\sigma(r_2)=0$. 
\end{proof}

For an algebra $R$ (possibly without unity) over a commutative ring $S$, the Dorroh extension $D$ of $R$ by $S$ is the ring $R\times S$, denoted by $D=R\ltimes S$, with usual addition and multiplication is defined via $(r_1,s_1)(r_2,s_2)=(r_1r_2+r_1s_2+r_2s_1,s_1s_2)$. For an $S$-algebra endomorphism $\sigma$ of $R$, the non-zero map $\bar{\sigma}: D\rightarrow D$ via $\bar{\sigma}(r,s)=(\sigma(r),s)$ is an endomorphism of $D$. Henceforth, $S$ denotes a commutative ring unless otherwise mentioned.
\begin{proposition}\label{Dorroh}
Let $R$ be an algebra over a domain $S$ and $\sigma$ an $S$-algebra monomorphism of $R$ such that $\sigma(1)=1$. Then, $R$ is $\sigma^{(m,n)}$-semicommutative if and only if the Dorroh extension $D$ of $R$ by $S$ is $\bar{\sigma}^{(m,n)}-semicommutative$.
\end{proposition}
\begin{proof}
Suppose that $R$ is $\sigma^{(m,n)}$-semicommutative. Let $(r_1,s_1), (r_2,s_2)\in D$ such that $(r_1,s_1)(r_2,s_2)=(0,0).$ Then, $(r_1r_2+r_1s_2+r_2s_1,s_1s_2)=(0,0).$ If $s_1=0$, then $(r_1r_2+r_1s_2,0)=(0,0)$, that is, $r_1(r_2+s_2)=0$. Since $R$ is $\sigma^{(m,n)}$-semicommutative,
\begin{equation}\label{D1}
\sigma^{m}(r_1)R\sigma^{n}(r_2+1s_2)=0	
\end{equation}
Let $(r,s)\in D$. Now  

	$\begin{aligned}
\bar{\sigma}^{m}((r_1,0))(r,s) \bar{\sigma}^{n}((r_2,s_2)) & = ({\sigma}^{m}(r_1),0)(r,s) ({\sigma}^{n}(r_2),s_2) \\ 
	& = (\sigma^m(r_1)r\sigma^n(r_2)+s\sigma^m(r_1)\sigma^{n}(r_2)+\sigma^{m}(r_1)rs_2\\ 
    &+s\sigma^m(r_1)s_2,0)\\
	&=(\sigma^m(r_1)r\sigma^n(r_2+1s_2)+\sigma^m(r_1)s\sigma^n(r_2+1s_2),0)\\
	&=0~ (\text{by equation}~ (\ref{D1})).
\end{aligned}$
If $s_2=0$, then $(r_1r_2+r_2s_1,0)=(0,0)=(r_1+s_1)r_2$. Since $R$ is $\sigma^{(m,n)}$-semicommutative,
\begin{equation}\label{D2}
	\sigma^{m}(r_1+s_1)R\sigma^{n}(r_2)=0	
\end{equation}
Proceeding as above, we get
$\bar{\sigma}^{m}((r_1,s_1))(r,s) \bar{\sigma}^{n}(r_2,0)=0$. \\
Therefore, $D$ is $\bar{\sigma}^{(m,n)}$-semicommutative. Whereas, the converse is trivial.

\end{proof}

\begin{lemma}\label{cs1}
Let $R$ be a $\sigma^{(m,n)}$-semicommutative ring. If $\sigma$ is monomorphism and $m<n$, then $\sigma(1)=1$.
\end{lemma}
\begin{proof}
	Observe that $\sigma(1)(1-\sigma(1))=0=(1-\sigma(1))(\sigma(1))$. This implies that $\sigma^{(m+1)}(1)\sigma^n(1-\sigma(1))=0=\sigma^m(1-\sigma(1))\sigma^{(n+1)}(1)$.  So, $\sigma^n(1-\sigma(1))=0$. Since $\sigma$ is monomorphism, $\sigma(1)=1$.
\end{proof}
By Proposition \ref{Dorroh} and Lemma \ref{cs1}, we obtain the following corollary.
\begin{corollary}
Let $S$ be a domain and $m,n$ integers with $m<n$. Suppose $R$ is an $S$-algebra with $\sigma (\neq 0)$ an $S$- monomorphism of $R$, then $R$ is $\sigma^{(m,n)}$-semicommutative if and only if the Dorroh extension $D$ of $R$ by $S$ is $\bar{\sigma}^{(m,n)}$-semicommutative.
\end{corollary}

The condition ``$\sigma$ is a monomorphism of $R$ is not superfluous in Proposition \ref{Dorroh}'' (see the following example).

\begin{example}
Take $R=\mathbb{Z}_2\times \mathbb{Z}_2.$ Define $\mathbb{Z}-$algebra endomorphism  $\sigma:R\rightarrow R$ via $\sigma((a,b))=(0,b)$. Clealy, $\sigma$ is not monomorphism. It is easy to check that $R$ is $\sigma^{(m,0)}$-semicommutative for all $m\in \mathbb{Z}^+$. 
Observe that $((1,1),1)((1,1),0)=0$ but $\bar{\sigma}^m((1,1),1)\sigma^0((1,1),0)=((1,0),0)\neq 0$. Therefore, the Dorroh extension $D=R\ltimes \mathbb{Z}$ is not $\bar{\sigma}^{(m,0)}$-semicommutative.

\end{example}

			\section{Declarations}\label{sec12}
            The authors have no conflict of interest to declare that are relevant to the content of this study.

\end{document}